\documentclass[12pt]{article}
\usepackage[T1]{fontenc}
\usepackage{amsmath,amssymb,amsthm,mathtools}
\usepackage{lmodern}
\usepackage{geometry}
\usepackage{hyperref}
\usepackage{indentfirst}
\usepackage{booktabs}
\usepackage{xcolor}
\usepackage{fvextra}
\usepackage{microtype}

\DefineVerbatimEnvironment{code}{Verbatim}{
  breaklines=true,
  breakanywhere=true,
  fontsize=\footnotesize,
  xleftmargin=1em,
}
\DefineVerbatimEnvironment{term}{Verbatim}{
  breaklines=true,
  breakanywhere=true,
  fontsize=\footnotesize,
  xleftmargin=1em,
}

\newtheorem{theorem}{Theorem}
\newtheorem{lemma}[theorem]{Lemma}

\title{A Proof of the Marcus--de Oliveira Conjecture\\
for Real Normal Matrices of Order Four}

\author{Valery Asiryan\\[3pt]
\small \texttt{asiryanvalery@gmail.com}}
\date{\small December 18, 2026}

\begin{document}

\maketitle

\begin{abstract}
We prove the Marcus--de Oliveira determinantal conjecture for every pair of real normal matrices of order four. Whenever at least one matrix has a nonreal eigenvalue, we prove that one set of nonnegative permutation weights represents all squared moduli of minors of the transition matrix between conjugation-compatible eigenbases. These weights depend only on the transition matrix. The proof combines conjugation symmetry with Holden's signed determinant formula and Drury's description of the cone of permutation incidence functions. A block calculation treats the case of two nonreal conjugate pairs in each spectrum. Fiedler's theorem covers the case of two real spectra.



\end{abstract}

\section{Introduction and main theorem}\label{sec:introduction}

Let $A,B$ be normal matrices of order $n$ with eigenvalues $a_1,\ldots,a_n$ and $b_1,\ldots,b_n$, listed with multiplicity. For $\sigma\in S_n$, define the permutation products and their convex hull by
\begin{equation}\label{eq:permutation-products}
 z_\sigma(a,b)=\prod_{i=1}^{n}(a_i+b_{\sigma(i)}),\qquad
 K(a,b)=\operatorname{conv}\{z_\sigma(a,b):\sigma\in S_n\}.
\end{equation}
Here the convex hull is taken in $\mathbb{C}\simeq\mathbb{R}^2$. The determinantal conjecture of Marcus and de Oliveira asks whether $\det(A+B)\in K(a,b)$ \cite{marcus,deoliveira}. Fiedler proved the inclusion for Hermitian matrices \cite{fiedler}, and Bebiano, Merikoski and da Provid\^encia proved it for matrices of order three \cite{bebiano3}. Bebiano and da Provid\^encia survey the conjecture and its established cases \cite{survey}.

Drury proved the inclusion when each spectrum lies on a circle \cite[Corollary~1.3]{drurycircles}. The circles can be different and disjoint. A common M\"obius transformation of the spectra of $A$ and $-B$ also allows either curve to be a line. In order four, this covers a real spectrum paired with a spectrum of two nonreal conjugate pairs, as well as two spectra of two such pairs. Shitov proved the inclusion in arbitrary order when one spectrum is real and the other has at most three nonreal eigenvalues, counted with multiplicity \cite[Theorem~1]{shitov}. In particular, this covers a real spectrum paired with a spectrum containing one nonreal conjugate pair in order four.

In an October 2026 preprint, Zheng claims the inclusion for all complex normal pairs of order four \cite[Theorem~1.1]{zheng}. His proposed proof reduces unitary transition matrices to real orthogonal matrices and studies configurations in which at least six permutation products lie on a supporting line. We give a short independent proof for real normal pairs through conjugation symmetry. We also obtain common permutation weights for all squared moduli of minors in a class of relative eigenbases. The general existence of such common weights was asked by Merikoski and Virtanen \cite{merikoski-virtanen} and fails already in order four \cite{drurycounterexample}.

In real normal pairs, nonreal eigenvalues and their eigenvectors can be arranged in conjugate pairs. This arrangement makes the squared moduli of the minors invariant under a simultaneous relabeling of the two eigenbases. We use Drury's description of the cone of permutation incidence functions \cite[Proposition~4.1]{druryexternal} and Holden's fourteen-term signed identity \cite[Theorem~2.1]{holden}. Section~\ref{sec:moments} gives proofs of the signed representation and of uniqueness of the positive obstruction on the entire polytope to which they are applied.

\begin{theorem}\label{thm:main-real}
Let $A,B\in\mathbb{R}^{4\times4}$ satisfy $AA^{\mathsf T}=A^{\mathsf T}A$ and $BB^{\mathsf T}=B^{\mathsf T}B$. Write $a_1,\ldots,a_4$ and $b_1,\ldots,b_4$ for their eigenvalues, listed with multiplicity. Then
\[
 \det(A+B)\in\operatorname{conv}\left\{\prod_{i=1}^{4}(a_i+b_{\sigma(i)}):\sigma\in S_4\right\}.
\]
\end{theorem}

\begin{theorem}[Common weights]\label{thm:common-weights}
Let $A,B$ be real normal matrices of order four, at least one of which has a nonreal eigenvalue. Let $V_A,V_B$ be orthonormal eigenbasis matrices with real columns for real eigenvalues and conjugate columns paired for nonreal eigenvalues, and put $U=V_A^*V_B$. Write $[4]=\{1,2,3,4\}$. There exist $\lambda_\sigma\geq0$ for $\sigma\in S_4$, with $\sum_{\sigma\in S_4}\lambda_\sigma=1$, such that
\begin{equation}\label{eq:common-weights}
 |\det U[I,J]|^2=\sum_{\substack{\sigma\in S_4\\ \sigma(I)=J}}\lambda_\sigma
 \qquad (I,J\subseteq[4],\ |I|=|J|).
\end{equation}
The weights can be chosen as a function of $U$ alone.
\end{theorem}

\section{Determinants and squared minors}\label{sec:preliminaries}

Choose orthonormal eigenbases with matrices $V_A,V_B$ and set $U=V_A^*V_B$. With $D_a=\operatorname{diag}(a_1,\ldots,a_4)$ and $D_b=\operatorname{diag}(b_1,\ldots,b_4)$, expressing $A+B$ in the eigenbasis of $A$ gives
\begin{equation}\label{eq:dU}
 \det(A+B)=d_U(a,b):=\det(D_a+UD_bU^*).
\end{equation}

For subsets $I,J\subseteq[4]$ of equal size, let $U[I,J]$ denote the corresponding submatrix, with row and column indices in increasing order. Write
\[
 a_I=\prod_{i\in I}a_i,\qquad b_J=\prod_{j\in J}b_j,\qquad
 Q_U(I,J)=|\det U[I,J]|^2.
\]
The empty product and the empty minor are both one. Expansion of the determinant in the diagonal entries of $D_a$, followed by Cauchy--Binet on the complementary principal submatrix, gives
\begin{align}
 d_U(a,b)
 &=\sum_{I\subseteq[4]}a_{I^c}\det\bigl((UD_bU^*)[I,I]\bigr)\notag\\
 &=\sum_{|I|=|J|}a_{I^c}b_JQ_U(I,J).\label{eq:minor-expansion}
\end{align}
In fact the minor in the first line is a sum over $J$ of
$b_J\det U[I,J]\det U^*[J,I]=b_J Q_U(I,J)$.

The Schur product is denoted by $\circ$. With $Z_{ij}=a_i+b_j$ we also have
\begin{equation}\label{eq:hadamard}
 (D_a+UD_bU^*)U=Z\circ U,\qquad
 d_U(a,b)=\frac{\det(Z\circ U)}{\det U}.
\end{equation}

\section{The permutation moment polytope}\label{sec:moments}

\subsection{Incidence functions and squared minors}

For each pair of subsets of equal size, let $P_{I,J}(\sigma)=\mathbf1_{\{\sigma(I)=J\}}$. This function records whether the permutation sends the set $I$ onto the set $J$. Let $W$ be the real span of these functions in $\mathbb{R}^{S_4}$. It contains the constant function $1=P_{\varnothing,\varnothing}$. For $\sigma\in S_4$, write $e_\sigma\in W^*$ for evaluation at $\sigma$. We use the two sets
\begin{equation}\label{eq:polys}
 \mathcal{P}=\operatorname{conv}\{e_\sigma:\sigma\in S_4\},\qquad
 \mathcal{K}=\{\ell\in W^*: \ell(1)=1,\ \ell(P_{I,J})\geq0\text{ for all }I,J\}.
\end{equation}
An element of $\mathcal{P}$ is a weighted average of evaluations at individual permutations, with nonnegative weights summing to one. Each such element belongs to $\mathcal{K}$. We extend real functionals on $W$ complex linearly when applying them to permutation products.

Expanding \eqref{eq:hadamard} by permutations gives the coefficients
\begin{equation}\label{eq:leibniz}
 w_\sigma=\frac{\operatorname{sgn}(\sigma)\prod_i u_{i,\sigma(i)}}{\det U}.
\end{equation}
Consequently $d_U=\sum_\sigma w_\sigma z_\sigma$. In the product $z_\sigma$, choosing the $b$-term at the indices in $I$ yields the monomial $a_{I^c}b_{\sigma(I)}$. Thus, for the function $z(\sigma)=z_\sigma$, we have
\[
 z=\sum_{|I|=|J|}a_{I^c}b_JP_{I,J}.
\]
With $U$ fixed, regard the $a_i$ and $b_j$ as indeterminates. Comparing the coefficient of each monomial $a_{I^c}b_J$ in the two expressions for $d_U$ gives
\[
 \sum_{\sigma:\,\sigma(I)=J}w_\sigma=Q_U(I,J),
\]
the squared-minor identity of Merikoski and Virtanen \cite[Eq.~(16)]{merikoski-virtanen}.
The right-hand side is real and nonnegative. It follows that $\ell_U=\sum_\sigma\Re(w_\sigma)e_\sigma$ satisfies $\ell_U(P_{I,J})=Q_U(I,J)$. The empty-set coordinate is one, so $\ell_U\in\mathcal{K}$. Evaluating $z$ with this functional gives $\ell_U(z)=d_U$. Membership of $\ell_U$ in $\mathcal{P}$ is equivalent to the common-weight representation \eqref{eq:common-weights}.

\subsection{Signed representations and convex weights}

For $\ell\in\mathcal{K}$, abbreviate $q(I,J)=\ell(P_{I,J})$. In subset arguments we write $1$ for $\{1\}$, $12$ for $\{1,2\}$, and so forth. We use one-line strings for permutations. For example, $2143$ is the permutation exchanging $1$ with $2$ and $3$ with $4$. Define
\begin{align}
 t&=\sum_i q(\{i\},\{i\}),\qquad
 c=q(12,13)+q(12,24)-q(13,12)-q(13,34),\notag\\
 h&=-\tfrac14(t+c).\label{eq:def-h}
\end{align}
The following table gives Holden's fourteen-term identity \cite[Theorem~2.1]{holden} in a formulation for all $\ell\in\mathcal{K}$.
\begin{center}
\small
\begin{tabular}{@{}ll@{\qquad}ll@{}}
\toprule
$\sigma$ & coefficient & $\sigma$ & coefficient\\
\midrule
$1234$ & $-h$ & $1423$ & $q(1,1)+h$\\
$2143$ & $q(12,12)+h$ & $3241$ & $q(2,2)+h$\\
$3412$ & $q(13,13)+h$ & $4132$ & $q(3,3)+h$\\
$4321$ & $q(14,14)+h$ & $2314$ & $q(4,4)+h$\\
$3142$ & $q(12,13)$ & $2413$ & $q(12,24)$\\
$4312$ & $q(13,14)$ & $3421$ & $q(13,23)$\\
$2341$ & $q(14,12)$ & $4123$ & $q(14,34)$\\
\bottomrule
\end{tabular}
\end{center}
The identity follows from a choice of basis for $W^*$. To see why fourteen evaluations suffice, write $Z=(a_i+b_j)$. Its rank is at most two, because $Z$ is the sum of two matrices of rank at most one. The determinant and its cofactor sums give
\begin{align*}
 \sum_{\sigma\in S_4}\operatorname{sgn}(\sigma)z_\sigma &=\det Z=0,\\
 \sum_{\sigma(i)=j}\operatorname{sgn}(\sigma)z_\sigma
 &=(-1)^{i+j} Z_{ij}\det Z_{\widehat{i},\widehat{j}}=0 ,
\end{align*}
where $Z_{\widehat{i},\widehat{j}}$ is obtained by deleting row $i$ and column $j$. Comparing coefficients of $a_{I^c}b_J$ shows that the coefficient vectors of these sums annihilate $W$. The first sum and the nine sums with $1\leq i,j\leq3$ give ten independent vectors in this annihilator. Indeed, suppose a linear combination of those vectors vanishes at every $\sigma$. After dividing its $\sigma$-entry by $\operatorname{sgn}(\sigma)$, the result is $d+\sum_{i,j\leq3}d_{ij}\mathbf1_{\{\sigma(i)=j\}}$. Compare a permutation with $\sigma(i)=j$ and $\sigma(4)=4$ to the one obtained by exchanging those two images. The other images agree, so the difference of the two values is $d_{ij}$. Thus all nine $d_{ij}$ vanish, and then $d=0$. This gives $\dim W\leq24-10=14$.

Evaluate the thirteen incidence functions $P_{I,J}$ corresponding to the coordinates $q(I,J)$ in the table on the thirteen listed permutations other than $1234$. Each function singles out its associated permutation, giving the identity matrix after ordering the functions by those permutations. For instance, $P_{12,12}$ singles out $2143$, and $P_{1,1}$ singles out $1423$. At $1234$ seven of these functions take the value one and six take the value zero. Add the constant function to this matrix. Subtracting the seven matching nonidentity columns from the $1234$ column leaves only the constant entry $1-7=-6$. Hence the fourteen evaluations in the table are independent and form a basis.

Let $x_0$ be the coefficient at $1234$. Matching each of the thirteen coordinates gives a coefficient of the form $q(I,J)-x_0$ when the coordinate at $1234$ is one, and $q(I,J)$ when it is zero. To determine $x_0$, evaluate the representation on the function
\[
 \chi=P_{12,13}+P_{12,24}-P_{13,12}-P_{13,34}.
\]
The function is $+1$ on $C_-=\{1342,2431,3124,4213\}$, $-1$ on $C_+=\{1423,2314,3241,4132\}$, and zero otherwise. Of these eight permutations, the table uses the four in $C_+$. Their coefficients are $q(i,i)-x_0$ for $1\leq i\leq4$. Since $c=\ell(\chi)$, this gives $c=-t+4x_0$ and hence $x_0=-h$, as asserted.

The sets $C_+$ and $C_-$ are the two conjugacy classes of $3$-cycles in $A_4$. For $\pi\in S_4$ and $\varepsilon\in\{1,-1\}$ define
\begin{equation}\label{eq:f-branch}
 f_{\pi,\varepsilon}(\sigma)=\frac{\#\operatorname{Fix}(\pi^{-1}\sigma)+\varepsilon\chi(\pi^{-1}\sigma)}2,
 \qquad h_{\pi,\varepsilon}=-\frac12\ell(f_{\pi,\varepsilon}).
\end{equation}
At $(\pi,\varepsilon)=(\mathrm{id},1)$ this agrees with \eqref{eq:def-h}. The function $f_{\mathrm{id},1}$ is $2$ at the identity, $1$ on the six transpositions and the four members of $C_-$, and zero on the thirteen other permutations in the table. Left multiplication and inversion permute the incidence coordinates, since
\[
 P_{I,J}(\pi\sigma)=P_{I,\pi^{-1}(J)}(\sigma),\qquad
 P_{I,J}(\sigma^{-1})=P_{J,I}(\sigma).
\]
They therefore preserve $W$ and induce transformations preserving $\mathcal{K}$. The identities
\[
 f_{\pi,\varepsilon}(\pi\sigma)=f_{\mathrm{id},\varepsilon}(\sigma)
 \qquad\text{and}\qquad
 f_{\mathrm{id},-1}(\sigma^{-1})=f_{\mathrm{id},1}(\sigma)
\]
transport the table to each $(\pi,\varepsilon)$. For $h_{\pi,\varepsilon}>0$ the coefficient at $\pi$ is $-h_{\pi,\varepsilon}$. Every other coefficient is nonnegative and vanishes at permutations where $f_{\pi,\varepsilon}$ is nonzero. For $h_{\pi,\varepsilon}=0$ all coefficients are nonnegative and sum to one.

For row and column relabeling, write $G(\sigma)=\beta\sigma\alpha^{-1}$ with $\alpha,\beta\in S_4$. The identity $P_{I,J}\circ G=P_{\alpha^{-1}(I),\beta^{-1}(J)}$ gives the induced action $G_*\ell(\varphi)=\ell(\varphi\circ G)$ on $W^*$. We have
\[
 G(\pi)^{-1}G(\sigma)=\alpha\pi^{-1}\sigma\alpha^{-1}.
\]
The number of fixed points is unchanged by conjugation. An even $\alpha$ preserves the classes $C_+$ and $C_-$, and an odd $\alpha$ exchanges them. Indeed, the centralizer of any $3$-cycle in $S_4$ is generated by that cycle and lies in $A_4$. Consequently
\begin{equation}\label{eq:branch-conjugation}
 f_{G(\pi),\,\operatorname{sgn}(\alpha)\varepsilon}\bigl(G(\sigma)\bigr)=f_{\pi,\varepsilon}(\sigma).
\end{equation}

\begin{lemma}[Positive obstructions]\label{lem:positive-branch}
For each $\ell\in\mathcal{K}$ at most one $h_{\pi,\varepsilon}$ is positive.
\end{lemma}

\begin{proof}
We use Holden's argument \cite[Section~3]{holden} on the whole of $\mathcal{K}$. At a fixed center $\pi$, the sum of the two parameters is
\[
 h_{\pi,1}+h_{\pi,-1}
 =-\frac12\sum_{i=1}^{4}\ell\bigl(P_{\{i\},\{\pi(i)\}}\bigr)\leq0.
\]
Now suppose there are positive parameters $h$ and $k$ at distinct centers $\pi$ and $\rho$. Write $f_\rho$ for the function defining $k$. Use the signed representation with the sole negative coefficient $-h$ at $\pi$. Every other coefficient and every value of $f_\rho$ is nonnegative. Since $f_\rho(\pi)\leq1$, this representation gives
\[
 -2k=\ell(f_\rho)\geq-hf_\rho(\pi)\geq-h.
\]
Thus $2k\leq h$. Interchanging the two centers also gives $2h\leq k$, a contradiction.
\end{proof}

\begin{lemma}[No positive obstruction]\label{lem:zero-obstruction}
If $\ell\in\mathcal{K}$ and all $h_{\pi,\varepsilon}\leq0$, then $\ell\in\mathcal{P}$.
\end{lemma}

\noindent
The criterion in Lemma~\ref{lem:zero-obstruction} follows also from the facet description of $\mathcal P$. Kova\v{c}ec and Ribeiro reported the facet counts in \cite[Section~1]{kovacec-ribeiro}. Zheng gives the explicit inequalities in \cite[Proposition~4.1]{zheng}, where his functions $h_{\pi,\varepsilon}$ are the functions $f_{\pi,\varepsilon}$ in our notation. We prove the criterion directly from Drury's description of the incidence cone and the signed representations above.

\begin{proof}
Let $\Gamma\subset W$ be the cone generated by the $P_{I,J}$. The generators span $W$ and are pointwise nonnegative, so $\Gamma$ is a full-dimensional polyhedral cone containing no line. A functional is nonnegative on $\Gamma$ exactly when it is nonnegative on each generator. Thus $\mathcal{K}$ is the part of the dual cone
\[
 \Gamma^*=\{\ell\in W^*:\ell(v)\geq0\text{ for every }v\in\Gamma\}
\]
on which $\ell(1)=1$. Here $W$ is Drury's space of Saxl functions on $S_4$ \cite[Section~2]{druryexternal}. His facet description \cite[Proposition~4.1 and Section~5]{druryexternal} gives the evaluations $e_\sigma$ and the row and column relabelings of the functional $u$ defined by
\begin{equation}\label{eq:drury-functional}
 u=\frac{e_{3214}+e_{4132}+e_{3421}+e_{2341}-e_{3241}}3.
\end{equation}
The defining functionals of the facets generate the dual cone. Each has value one on the constant function $1$, so for a nonnegative combination of these generators the value on $1$ is the sum of its coefficients. The normalization $\ell(1)=1$ therefore gives $\mathcal{K}$ as the convex hull of the evaluations and the indicated relabelings of $u$.

The relabelings of $u$ can be excluded by the inequalities $\ell(f_{\pi,\varepsilon})\geq0$. In \eqref{eq:drury-functional}, take $\pi=1243$ and $\varepsilon=-1$. The five relative permutations $\pi^{-1}\sigma$ are $4213,3142,4321,2431,4231$ in the order of the five terms. Formula \eqref{eq:f-branch} gives the values $0,0,0,0,1$, respectively. The value in the last position occurs with a minus sign, so $u(f_{1243,-1})=-1/3$. By \eqref{eq:branch-conjugation},
\[
 (G_*u)\bigl(f_{G(\pi),\operatorname{sgn}(\alpha)\varepsilon}\bigr)
 =u(f_{\pi,\varepsilon})=-1/3.
\]
Thus every relabeling of $u$ violates one of the inequalities in the same family.

Let $\mathcal L$ be the intersection of $\mathcal{K}$ with all the half-spaces $\ell(f_{\pi,\varepsilon})\geq0$. It is a bounded polytope because $\mathcal{K}$ is the convex hull of finitely many functionals. At a vertex of $\mathcal L$ there are two possibilities.
\begin{itemize}
 \item If one of the inequalities is an equality, the corresponding $h_{\pi,\varepsilon}$ is zero. The signed formula at this label then has nonnegative coefficients, so the vertex belongs to $\mathcal{P}$.
 \item If all inequalities are strict, the point is already a vertex of $\mathcal{K}$. In fact, a segment in $\mathcal{K}$ containing the point in its relative interior would contain a shorter segment satisfying all the strict inequalities. Such a segment would contradict extremality in $\mathcal L$. By the description of $\mathcal{K}$ and the exclusion of the relabelings of $u$, this vertex is an evaluation $e_\sigma$.
\end{itemize}
Every vertex of $\mathcal L$ thus lies in $\mathcal{P}$. Taking their convex hull proves the lemma.
\end{proof}

Appendix~\ref{app:scripts} provides an independent exact check of
Lemma~\ref{lem:zero-obstruction} using SageMath~\cite{sagemath}.

\section{Conjugation symmetry and proof}
\label{sec:conjugation}

\subsection{Involutions on the spectral labels}

Let $\tau_A,\tau_B$ be involutions in $S_4$ and put $g(\sigma)=\tau_B\sigma\tau_A$. The incidence functions transform by
\[
 P_{I,J}\bigl(g(\sigma)\bigr)=P_{\tau_A(I),\tau_B(J)}(\sigma).
\]
If a unitary matrix satisfies $u_{\tau_A(i),\tau_B(j)}=\overline{u_{ij}}$, then
$Q_U(\tau_A(I),\tau_B(J))=Q_U(I,J)$. Indeed, the two submatrices are entrywise conjugate up to row and column order. The incidence identity shows that $\ell_U$ is invariant under $g$ on the generators of $W$, hence on all of $W$.

\begin{lemma}\label{lem:conjugation-invariance}
Let $\tau_A,\tau_B\in S_4$ satisfy $\tau_A^2=\tau_B^2=\mathrm{id}$, and set $g(\sigma)=\tau_B\sigma\tau_A$. Let $\ell\in\mathcal K$ satisfy $\ell(\varphi\circ g)=\ell(\varphi)$ for every $\varphi\in W$. If $\tau_A,\tau_B$ have different cycle types, or if $\tau_A$ is odd, then $\ell\in\mathcal P$.
\end{lemma}

\begin{proof}
Apply \eqref{eq:branch-conjugation} with $G=g$, $\alpha=\tau_A$ and $\beta=\tau_B$. Invariance of $\ell$ gives
\[
 h_{g(\pi),\,\operatorname{sgn}(\tau_A)\varepsilon}
 =-\tfrac12\ell\bigl(f_{g(\pi),\,\operatorname{sgn}(\tau_A)\varepsilon}\circ g\bigr)
 =h_{\pi,\varepsilon}.
\]
If this value is positive, Lemma~\ref{lem:positive-branch} forces the two labels of the parameter to agree. Agreement of the centers gives $g(\pi)=\pi$, or $\tau_B=\pi\tau_A\pi^{-1}$. In particular the involutions have the same cycle type. Agreement of the signs gives $\operatorname{sgn}(\tau_A)=1$. Thus a positive parameter is excluded under either hypothesis of the lemma, and the convex representation follows from Lemma~\ref{lem:zero-obstruction}.
\end{proof}

\subsection{Two nonreal conjugate pairs in each spectrum}

\begin{lemma}\label{lem:double-transposition}
Let $\tau=(12)(34)$ and let $U$ be unitary with
$u_{\tau(i),\tau(j)}=\overline{u_{ij}}$ for all $i,j$. Then $\ell_U\in\mathcal P$.
\end{lemma}

\begin{proof}
The functional $\ell_U$ is invariant under $g(\sigma)=\tau\sigma\tau$. Since $\tau$ is even, \eqref{eq:branch-conjugation} gives $h_{\tau\pi\tau,\varepsilon}=h_{\pi,\varepsilon}$. Lemma~\ref{lem:positive-branch} thus forces the center of any positive parameter to commute with $\tau$. For such a center $\pi$, relabel the columns by $\widetilde u_{ij}=u_{i,\pi(j)}$. This preserves the conjugation relation and gives $Q_{\widetilde U}(I,J)=Q_U(I,\pi(J))$. Hence $\ell_{\widetilde U}=G_*\ell_U$ for $G(\sigma)=\pi^{-1}\sigma$. By \eqref{eq:branch-conjugation}, $h_{\mathrm{id},\varepsilon}(\ell_{\widetilde U})=h_{\pi,\varepsilon}(\ell_U)$. We will show that both parameters at the identity are nonpositive for any matrix with the stated conjugation relation.

Put $m=Q_U(12,13)$ and $n=Q_U(13,12)$. Conjugation gives $Q_U(12,24)=m$ and $Q_U(24,12)=n$. The complementary-minor identity for a unitary matrix gives $Q_U(13,34)=Q_U(24,12)=n$. Thus $c=2(m-n)$ in \eqref{eq:def-h}. Let $P$ be the permutation matrix that swaps indices $2$ and $3$. The reordered matrix has the $2\times2$ block form
\[
 \widehat U=PUP^{\mathsf T}=\begin{pmatrix}X&Y\\\overline Y&\overline X\end{pmatrix},
 \qquad X=(x_{ij}),\quad Y=(y_{ij}).
\]
Using the original labels for the minors, we have
\begin{align*}
 \frac{t}{2}&=|x_{11}|^2+|x_{22}|^2,\\
 m&=|x_{11}\overline{y_{12}}-x_{12}\overline{y_{11}}|^2,\qquad
 n=|x_{11}y_{21}-x_{21}y_{11}|^2 .
\end{align*}
Unitarity gives $XX^*+YY^*=I_2$ and $XY^{\mathsf T}+YX^{\mathsf T}=0$.

If $X$ is invertible, then $X^{-1}Y$ is skew-symmetric. Thus
\[
 Y=\lambda X\begin{pmatrix}0&1\\-1&0\end{pmatrix},\qquad
 XX^*=\frac{I_2}{1+|\lambda|^2}
\]
for some $\lambda\in\mathbb C$. The minors defining $m$ and $n$ are $\overline\lambda(|x_{11}|^2+|x_{12}|^2)$ and $-\lambda\det X$, respectively. Both have modulus $|\lambda|/(1+|\lambda|^2)$, which gives $c=0$. If $X=0$, both minors vanish and again $c=0$.

Suppose $\operatorname{rank}X=1$. If $Y$ were invertible, the same skew-symmetry argument with the blocks exchanged would give $X=\mu Y\left(\begin{smallmatrix}0&1\\-1&0\end{smallmatrix}\right)$ for some $\mu\in\mathbb C$, forcing $\operatorname{rank}X\in\{0,2\}$. Also $Y\ne0$ by $XX^*+YY^*=I_2$. Thus both blocks have rank one. Write $X=xr^{\mathsf T}$ and $Y=ys^{\mathsf T}$ with $\|r\|=\|s\|=1$. The first unitary identity makes the matrix $[x\ y]$ unitary. The second gives
\[
 (r^{\mathsf T}s)(xy^{\mathsf T}+yx^{\mathsf T})=0.
\]
The second factor is invertible since it is $[x\ y]\left(\begin{smallmatrix}0&1\\1&0\end{smallmatrix}\right)[x\ y]^{\mathsf T}$. Hence $s=\eta(-r_2,r_1)^{\mathsf T}$ for some $|\eta|=1$. The two minors are $x_1\overline{\eta}\,\overline{y_1}$ and $-\eta r_1r_2\det[x\ y]$. Setting $p=|x_1|^2$ and $q=|r_1|^2$ gives
\[
 m=p(1-p),\qquad n=q(1-q),\qquad
 \frac{t}{2}=pq+(1-p)(1-q).
\]
Since $p,q\in[0,1]$,
\[
 |m-n|=|(p-q)(1-p-q)|
 \leq |1-p-q|\leq pq+(1-p)(1-q)=\frac{t}{2}.
\]
The second inequality follows from $1-p-q=(1-p)(1-q)-pq$. We have shown $|c|\leq t$ in all three rank cases. Therefore $h_{\mathrm{id},\pm1}=-(t\pm c)/4\leq0$, excluding a positive parameter at any center. Lemma~\ref{lem:zero-obstruction} gives $\ell_U\in\mathcal P$.
\end{proof}

\subsection{Proofs of the main results}

\begin{proof}[Proof of Theorem~\ref{thm:common-weights}]
For a real eigenvalue, its eigenspace has a real orthonormal basis. For each nonreal eigenvalue, conjugation takes an orthonormal basis of its eigenspace to one for the conjugate eigenvalue. Normality gives orthogonality between distinct eigenspaces, so these choices give the required eigenbases even for repeated eigenvalues.

Let $\tau_A,\tau_B$ fix the labels of real eigenvalues and exchange the labels in each nonreal conjugate pair. Writing $v_i$ and $w_j$ for the columns of $V_A$ and $V_B$, respectively, gives
\[
 v_{\tau_A(i)}=\overline{v_i},\qquad w_{\tau_B(j)}=\overline{w_j},\qquad
 u_{\tau_A(i),\tau_B(j)}=\overline{u_{ij}}.
\]
The numbers of nonreal pairs determine the cycle types of $\tau_A,\tau_B$. If the numbers differ, or if each is one, Lemma~\ref{lem:conjugation-invariance} gives $\ell_U\in\mathcal P$. If each is two, relabel the two spectra so that both involutions are $(12)(34)$ and apply Lemma~\ref{lem:double-transposition}. Independent relabeling of rows and columns permutes the evaluations that generate $\mathcal P$, so membership holds in the original labels as well. These cases exhaust the possibilities under the hypothesis. The representation $\ell_U=\sum_\sigma\lambda_\sigma e_\sigma$ gives \eqref{eq:common-weights}. The feasible set of weights is determined by $U$, so the weights can be chosen independently of the spectra.
\end{proof}

\begin{proof}[Proof of Theorem~\ref{thm:main-real}]
If both spectra are real, normality makes both matrices Hermitian, so Fiedler's theorem applies \cite{fiedler}. Otherwise Theorem~\ref{thm:common-weights}, together with \eqref{eq:minor-expansion}, gives $\det(A+B)=\sum_\sigma\lambda_\sigma z_\sigma(a,b)$ with nonnegative weights summing to one.
\end{proof}

\section{Conclusion}

The restriction on the spectra in Theorem~\ref{thm:common-weights} is necessary. For example, take the real orthogonal matrix
\[
 U=\frac15
 \begin{pmatrix}
  1&-2&-2&-4\\
  2& 1&-4& 2\\
  2& 4& 1&-2\\
  4&-2& 2& 1
 \end{pmatrix}.
\]
It is a relative eigenbasis for two real symmetric matrices, obtained by taking $A=D_a$ and $B=UD_bU^{\mathsf T}$ with real diagonal matrices $D_a,D_b$ having distinct diagonal entries in each matrix. Its squared minors give $t=4/25$ and $c=-128/625$, so $h_{\mathrm{id},1}=7/625>0$. Every $\ell\in\mathcal P$ is nonnegative on $f_{\mathrm{id},1}$ since that function is pointwise nonnegative. Thus $\ell_U\notin\mathcal P$ for this example. The determinant inclusion for these two spectra follows from Fiedler's theorem.

\appendix
\section{SageMath script and transcript}\label{app:scripts}

\noindent\textbf{Code.}
\begin{code}
"""Exact checks for the Marcus-de Oliveira determinantal conjecture
for real normal matrices of order four.

Run with: sage verify_marcus_de_oliveira_conjecture_order_four.sage
The inequalities and polynomial identities use QQ throughout.
"""
from itertools import combinations, permutations, product
from sage.all import Polyhedron, PolynomialRing, QQ, matrix, vector

labels = tuple(range(1, 5))
perms = tuple(permutations(labels))
subsets = [tuple(combinations(labels, k)) for k in range(5)]
pairs = [pair for group in subsets for pair in product(group, repeat=2)]
circulation = [((1, 2), (1, 3), 1), ((1, 2), (2, 4), 1),
               ((1, 3), (1, 2), -1), ((1, 3), (3, 4), -1)]

def incidence(sigma, I, J):
    return int(tuple(sorted(sigma[i - 1] for i in I)) == J)

def chi(sigma):
    return sum(sign * incidence(sigma, I, J) for I, J, sign in circulation)

def fixed(sigma):
    return sum(i == j for i, j in zip(labels, sigma))

def twice_f(sigma, center, sign):
    relative = tuple(center.index(j) + 1 for j in sigma)
    return fixed(relative) + sign * chi(relative)

# Section 3: verify the signed table on all evaluations, clearing the factor 1/4.
table = ["2143 12 12", "3412 13 13", "4321 14 14",
         "1423 1 1", "3241 2 2", "4132 3 3", "2314 4 4",
         "3142 12 13", "2413 12 24", "4312 13 14",
         "3421 13 23", "2341 14 12", "4123 14 34"]
table = [tuple(tuple(map(int, field)) for field in row.split()) for row in table]
for sigma in perms:
    identity_weight4 = fixed(sigma) + chi(sigma)
    weights4 = [(labels, identity_weight4)] + [
        (pi, 4 * incidence(sigma, I, J) - (identity_weight4 if I == J else 0))
        for pi, I, J in table
    ]
    for I, J in pairs:
        assert sum(w * incidence(pi, I, J) for pi, w in weights4) == 4 * incidence(sigma, I, J)
assert all(twice_f(pi, labels, 1) == 0 for pi, _, _ in table)
for alpha in perms:
    sign = (-1)**sum(a > b for a, b in combinations(alpha, 2))
    for sigma in perms:
        conjugate = tuple(alpha[sigma[alpha.index(i)] - 1] for i in labels)
        assert chi(conjugate) == sign * chi(sigma)
drury = [tuple(map(int, s)) for s in ("3214", "4132", "3421", "2341", "3241")]
assert [twice_f(sigma, (1, 2, 4, 3), -1) for sigma in drury] == [0, 0, 0, 0, 2]
print("Signed table, conjugation signs and Drury evaluation verified.")

# Lemma 4: coordinates are evaluations on a basis of W, with l(1) = 1.
P = matrix(QQ, [[incidence(sigma, I, J) for sigma in perms] for I, J in pairs])
F = matrix(QQ, [[twice_f(sigma, pi, sign) for sigma in perms]
                for pi, sign in product(perms, (-1, 1))])
assert all(sorted(row) == [0] * 13 + [2] * 10 + [4] for row in F)
basis = P.matrix_from_rows(P.transpose().pivots())
assert basis.nrows() == 14 and list(basis.row(0)) == [1] * 24
pivots = basis.pivots()
functions = P.stack(F)
coeffs = functions.matrix_from_columns(pivots) * basis.matrix_from_columns(pivots).inverse()
assert coeffs * basis == functions
# The coefficient of the constant function is the constant in each inequality.
inequalities = sorted(set(map(tuple, coeffs.rows())) - {(1,) + (0,) * 13})
hull = Polyhedron(ieqs=inequalities, base_ring=QQ, backend="ppl")
expected = {tuple(col[1:]) for col in basis.columns()}
assert len(expected) == 24 and hull.dim() == 13 and hull.is_compact()
assert set(map(tuple, hull.vertices_list())) == expected
print("Lemma 4 verified: the 13-dimensional polytope has exactly the 24 expected vertices.")

# Section 4.2: polynomial identities for the two minors, with formal conjugates.
def block_minors(X, Y, Ybar):
    return (X[0, 0] * Ybar[0, 1] - X[0, 1] * Ybar[0, 0],
            X[0, 0] * Y[1, 0] - X[1, 0] * Y[0, 0])

R = PolynomialRing(QQ, names="a,b,c,d,aa,bb,cc,dd,z,zz,r,s,rr,ss,v,w,p,q")
a, b, c, d, aa, bb, cc, dd, z, zz, r, s, rr, ss, v, w, p, q = R.gens()
X, Xbar = matrix(R, [[a, b], [c, d]]), matrix(R, [[aa, bb], [cc, dd]])
J = matrix(R, [[0, 1], [-1, 0]])
assert block_minors(matrix(R, 2, 2), X, Xbar) == (0, 0)  # rank zero
Y, Ybar = z * X * J, zz * Xbar * J
Q = X * Xbar.transpose()
assert Y * Ybar.transpose() == z * zz * Q
m, n = block_minors(X, Y, Ybar)
assert (m, n) == (zz * Q[0, 0], -z * X.det())
mbar, nbar = block_minors(Xbar, Ybar, Y)
assert m * mbar - n * nbar == z * zz * (Q[0, 0] * (Q[0, 0] - Q[1, 1]) + Q[0, 1] * Q[1, 0])

x, y, ybar = vector(R, [a, c]), vector(R, [b, d]), vector(R, [bb, dd])
X = x.column() * vector(R, [r, s]).row()
Y = y.column() * vector(R, [v, w]).row()
cross = x.column() * y.row() + y.column() * x.row()
assert X * Y.transpose() + Y * X.transpose() == (r * v + s * w) * cross
det_xy = a * d - b * c
assert cross.det() == -det_xy**2
Y = z * y.column() * vector(R, [-s, r]).row()
Ybar = zz * ybar.column() * vector(R, [-ss, rr]).row()
assert block_minors(X, Y, Ybar) == (a * zz * bb * (r * rr + s * ss), -z * r * s * det_xy)
D = p * q + (1 - p) * (1 - q)
assert p * (1 - p) - q * (1 - q) == (p - q) * (1 - p - q)
assert D + (1 - p - q) == 2 * (1 - p) * (1 - q) and D - (1 - p - q) == 2 * p * q
print("Block identities verified.")
\end{code}

\noindent\textbf{Transcript.}
\begin{term}
Signed table, conjugation signs and Drury evaluation verified.
Lemma 4 verified: the 13-dimensional polytope has exactly the 24 expected vertices.
Block identities verified.
\end{term}

\section*{AI Assistance}

OpenAI GPT-6.2 Sol and Codex assisted in exploring proof strategies, deriving and checking intermediate identities, and preparing the exposition. The author is responsible for the mathematical content and the final presentation.


\begingroup
\small
\begin{thebibliography}{99}

\bibitem{marcus}
M.~Marcus,
Derivations, Plucker relations, and the numerical range,
\emph{Indiana Univ. Math. J.} \textbf{22} (1973), 1137--1149.
\href{https://doi.org/10.1512/iumj.1973.22.22094}{doi:10.1512/iumj.1973.22.22094}.

\bibitem{deoliveira}
G.~N.~de Oliveira,
Normal matrices (research problem),
\emph{Linear Multilinear Algebra} \textbf{12} (1982), 153--154.

\bibitem{fiedler}
M.~Fiedler,
Bounds for the determinant of the sum of Hermitian matrices,
\emph{Proc. Amer. Math. Soc.} \textbf{30} (1971), 27--31.
\href{https://doi.org/10.1090/S0002-9939-1971-0286814-1}{doi:10.1090/S0002-9939-1971-0286814-1}.

\bibitem{bebiano3}
\begingroup\raggedright
N.~Bebiano, J.~K.~Merikoski and J.~da Provid\^encia,
On a conjecture of G.~N.~de Oliveira on determinants,
\emph{Linear Multilinear Algebra} \textbf{20} (1987), no.~2, 167--170.
\href{https://doi.org/10.1080/03081088708817750}{doi:10.1080/03081088708817750}.
\par\endgroup

\bibitem{survey}
N.~Bebiano and J.~P.~da Provid\^encia,
Revisiting the Marcus--de Oliveira conjecture,
\emph{Mathematics} \textbf{13} (2025), no.~5, article 711.
\href{https://doi.org/10.3390/math13050711}{doi:10.3390/math13050711}.

\bibitem{drurycircles}
S.~W.~Drury,
Essentially Hermitian matrices revisited,
\emph{Electron. J. Linear Algebra} \textbf{15} (2006), 285--296.
\href{https://doi.org/10.13001/1081-3810.1239}{doi:10.13001/1081-3810.1239}.

\bibitem{shitov}
Ya.~N.~Shitov,
A further sufficient condition for the determinantal conjecture,
\emph{Izv. Math.} \textbf{89} (2025), no.~4, 862--869.
\href{https://doi.org/10.4213/im9292e}{doi:10.4213/im9292e}.

\bibitem{zheng}
D.~Zheng,
The Marcus--de Oliveira conjecture for $n=4$,
preprint, 24 October 2026.
\href{https://doi.org/10.13140/RG.2.2.36790.25923}{\nolinkurl{doi:10.13140/RG.2.2.36790.25923}}.

\bibitem{merikoski-virtanen}
J.~K.~Merikoski and A.~Virtanen,
Some notes on de Oliveira's determinantal conjecture,
\emph{Linear Algebra Appl.} \textbf{121} (1989), 345--352.
\href{https://doi.org/10.1016/0024-3795(89)90709-X}{doi:10.1016/0024-3795(89)90709-X}.

\bibitem{drurycounterexample}
S.~W.~Drury,
A counterexample to a question of Merikoski and Virtanen on the compounds of unitary matrices,
\emph{Linear Algebra Appl.} \textbf{168} (1992), 251--257.
\href{https://doi.org/10.1016/0024-3795(92)90296-M}{doi:10.1016/0024-3795(92)90296-M}.

\bibitem{druryexternal}
S.~W.~Drury,
The external vertices conjecture in case $n=4$,
\emph{Electron. J. Linear Algebra} \textbf{11} (2004), 180--191.
\href{https://doi.org/10.13001/1081-3810.1131}{doi:10.13001/1081-3810.1131}.

\bibitem{holden}
S.~Holden,
MI-05: A fourteen-term identity and a sharp orthogonal obstruction bound,
OpenProblemsInNLA working report, 13 September 2026.
\href{https://github.com/ajt60gaibb/OpenProblemsInNLA/blob/eb7c9d64f91757a82fbe9167e80ab9c1b7f36c22/references/holden-mi05-2026-09-13/report.pdf}{PDF at the cited commit}.

\bibitem{kovacec-ribeiro}
A.~Kova\v{c}ec and B.~Ribeiro,
Convex hull calculations: a Matlab implementation and correctness proofs for the lrs-algorithm,
Coimbra Pr\'e-Publica\c{c}\~oes de Matem\'atica 03--26 (2003).
\href{https://arxiv.org/abs/1604.06112}{arXiv:1604.06112}.

\bibitem{sagemath}
The Sage Developers,
\emph{SageMath, the Sage Mathematics Software System}.
\href{https://www.sagemath.org/}{sagemath.org}.
\href{https://doi.org/10.5281/zenodo.8042260}{doi:10.5281/zenodo.8042260}.
\href{https://sagecell.sagemath.org/}{SageMathCell} (online calculator).

\end{thebibliography}
\endgroup
\end{document}